\documentclass[11pt,twoside]{article}
\usepackage[hmargin=3cm,vmargin=1in,a4paper,centering]{geometry}
\usepackage[T1]{fontenc}
\usepackage[lining]{ebgaramond}
\usepackage{amsmath,amsthm}
\usepackage[ebgaramond]{newtxmath}
\usepackage{mleftright}
\mleftright
\usepackage[nobottomtitles]{titlesec}
\titleformat{\section}{\normalfont\large\bfseries}{\filcenter\S\thesection.}{1ex}{\filcenter}
\titleformat{\subsection}{\normalfont\bfseries}{\filcenter\S\thesubsection.}{1ex}{\filcenter}

\usepackage{graphicx}
\usepackage{epstopdf}
\usepackage[hidelinks]{hyperref}
\allowdisplaybreaks
\theoremstyle{plain}
\newtheorem{theorem}{Theorem}[section]
\newtheorem{proposition}[theorem]{Proposition}
\newtheorem{lemma}[theorem]{Lemma}
\newtheorem{corollary}[theorem]{Corollary}
\newtheorem{conjecture}[theorem]{Conjecture}
\theoremstyle{definition}
\newtheorem{definition}[theorem]{Definition}
\newtheorem{remark}[theorem]{Remark}
\newtheorem{example}[theorem]{Example}
\numberwithin{equation}{section}

\newcommand{\R}{\mathbb R}
\newcommand{\C}{\mathbb C}
\newcommand{\N}{\mathbb N}
\newcommand{\Z}{\mathbb Z}
\newcommand{\Om}{\Omega}
\newcommand{\sh}{\sharp}
\DeclareMathOperator{\Hol}{Hol}
\DeclareMathOperator{\dist}{dist}
\renewcommand{\Re}{\operatorname{Re}}
\renewcommand{\Im}{\operatorname{Im}}
\renewcommand\footnotemark{}

\title{Steklov eigenfunctions with entire extensions}
\author{Dmitry Khavinson\thanks{\textbf{D. K.: }Department of Mathematics and Statistics, University of South Florida,
Tampa, FL, USA; \href{mailto:dkhavins@usf.edu}{\nolinkurl{dkhavins@usf.edu}}}
\and
Iosif Polterovich\thanks{\textbf{I. P.: }D\'epartement de math\'ematiques et de statistique, Universit\'e de
Montr\'eal, Montr\'eal, QC, Canada;
\href{mailto:iossif@dms.umontreal.ca}{\nolinkurl{iossif@dms.umontreal.ca}}}
\and
Miquel Saucedo\thanks{\textbf{M. S.: }Centre de Recerca Matem\`atica, Bellaterra (Barcelona), Spain;
\href{mailto:msaucedo@crm.cat}{\nolinkurl{msaucedo@crm.cat}}}
\and
Sergey Tikhonov\thanks{\textbf{S. T.: }ICREA, Barcelona, Spain; Centre de Recerca Matem\`atica, Bellaterra
(Barcelona), Spain; Universitat Aut\`onoma de Barcelona, Spain;
\href{mailto:stikhonov@crm.cat}{\nolinkurl{stikhonov@crm.cat}}}}
\date{\today}

\begin{document}
\maketitle

\begin{abstract}
We study Steklov eigenfunctions on bounded simply connected planar domains with real
analytic boundary that extend harmonically to the whole plane.
Obstructions to such extensions are obtained in terms of the singularities of the Schwarz function of the boundary. 
The existence of
even one nonconstant Steklov eigenfunction with this property is shown to be, in an appropriate
sense, non-generic.  Moreover,  it forces the domain to be a disk whenever the derivative of the Schwarz
function extends meromorphically to the interior. In particular, this applies to quadrature domains. We also compare these results with their counterparts for Dirichlet eigenfunctions.
\end{abstract}

\begingroup\small\noindent
\par\endgroup

\section{Introduction and main results}
Let ${ \Om\subset\R^2\simeq\C}$ be a bounded simply connected domain with real
analytic boundary (or analytic domain for short), and write
$\Gamma=\partial\Om$. Consider the Dirichlet eigenvalue problem
\[
-\Delta u=\lambda u\quad\text{in }\Om,\qquad u=0\quad\text{on }\Gamma.
\]
We call a Dirichlet eigenfunction \emph{entire-extendible} if it extends to a real analytic function on $\R^2$. By analytic continuation, the extension satisfies the same Helmholtz equation throughout $\R^2$. In fact,  it extends holomorphically to $\C^2$ (see
Lemma~\ref{lem:dir-complexification} below), which motivates the terminology.

It is well known that every Dirichlet eigenfunction of an ellipse is entire-extendible.
Indeed, in elliptic coordinates the variables separate, and there exists a
basis of eigenfunctions given by  products of angular Mathieu functions and
regular radial Mathieu functions~\cite{McL47}.
The result then follows from the integral representations of these products in terms of plane waves~\cite[section 28.28]{NIS}.

We are not aware of other examples of planar domains with real analytic boundaries such that all their Dirichlet eigenfunctions are entire-extendible. This leads us to the following conjecture.
\begin{conjecture}\label{conj:dirichlet}
If all Dirichlet eigenfunctions of $\Om$ are entire-extendible, then
$\Om$ is an ellipse.
\end{conjecture}
For domains with algebraic boundary, this question was posed by
Agranovsky, Khavinson and Shapiro in 2011 (cf. ~\cite[The epilogue]{Khavinson2022Continuation}). Here we formulate it in the
larger class of domains with real analytic boundary. The requirement
that  all eigenfunctions are entire-extendible is essential: it is easy to construct nonelliptical analytic domains admitting individual Dirichlet eigenfunctions with this property, see Remark \ref{rem:existsingledir}. Some regularity assumption on the boundary is necessary for the conjecture to hold. { Indeed, all Dirichlet eigenfunctions of rectangles, equilateral triangles, right isosceles triangles, and triangles with angles $\pi/6$, $\pi/3$, and $\pi/2$ are trigonometric and hence entire-extendible. These are the only polygons for which all Dirichlet eigenfunctions are entire-extendible; see~\cite{RowlettEtAl2021}.}

Conjecture \ref{conj:dirichlet} is in part motivated by the Khavinson--Shapiro conjecture for the classical Dirichlet problem.  It was proved in~\cite{KS1992Entire} that
on an ellipsoid in $\R^n$, harmonic solutions with boundary data given
by restrictions of entire functions on $\C^n$ extend harmonically to
all of $\R^n$, and it was asked whether this property characterizes ellipsoids.
The related polynomial formulation asserts that ellipsoids are the only
bounded domains for which every polynomial boundary datum has a
polynomial harmonic solution. Several results supporting this conjecture were obtained in~\cite{Render2008Bargmann,Render2015Algebraic}. Recently, a proof of the planar
Khavinson--Shapiro conjecture in its polynomial formulation for bounded  { finitely connected Jordan domains
was presented in  \cite{ShaoZhan2026}.
Following this work, E. Lundberg  and H. Render  \cite{LuRe}
obtained a different proof  of the same result for arbitrary bounded domains.}

We now turn to the Steklov analogue of Conjecture~\ref{conj:dirichlet}. Recall that the Steklov problem is defined as
\begin{equation}\label{eq:steklov}
\Delta u=0 \ \text{ in }\Om,\qquad \partial_n u=\sigma u \ \text{ on }\Gamma,
\end{equation}
where $n$ is the outward unit normal and $\sigma\ge 0$. Note that constant functions are the
eigenfunctions for $\sigma=0$.

\begin{definition}
A Steklov eigenfunction $u$ on $\Om$ is called \emph{entire-extendible} if there exists
a harmonic function $U$ on $\R^2$ such that $U|_\Om=u$.
\end{definition}
Note that in both Steklov and Dirichlet cases, entire extendibility is equivalent to admitting an entire  complexification on \(\mathbb C^2\). In the Steklov case, harmonicity also makes entire extendibility equivalent to being the real part of an entire function on \(\mathbb C\).

The Steklov problem has various applications, and it has been one of the central topics in spectral geometry over the past decade. Steklov eigenfunctions arise, for example, as vibration modes of a free membrane whose mass is concentrated along its boundary. For further background we refer to the surveys \cite{GirouardPolterovich2017,ColboisGirouardGordonSher2024} as well as to \cite[Chapter 7]{LMP23}.

It is immediate  that  Steklov eigenfunctions of a disk  extend harmonically to the
whole plane. However, unlike the Dirichlet case, this is no longer true for ellipses, see Corollary~\ref{cor:ellipse}. In the absence of other examples, we make the following conjecture.
\begin{conjecture}
\label{conj:A}
If all Steklov eigenfunctions of $\Om$ are entire-extendible, then $\Om$ is a disk. \footnote{While this paper was nearing completion, ChatGPT Astra 6.3 proposed a proof of this conjecture, which we plan to verify and present in a subsequent paper.  }
\end{conjecture}
The assumption  that {\it all} Steklov
eigenfunctions are entire-extendible is essential here. In
Section~\ref{sec:polynomial} we construct a strictly convex analytic
domain other than a disk admitting a nonconstant polynomial Steklov
eigenfunction.

The main focus of this paper is on obstructions to the entire extendibility of even a {\it single} nonconstant Steklov eigenfunction and the resulting rigidity phenomena.

Note also that it is well known, see \cite{Lew59} or the more general \cite[Proposition 2.4.1]{PST19}, that all Steklov eigenfunctions can be continued to a common neighbourhood of $\Omega$. In this work we are concerned with extension to the whole plane.
  \begin{remark}
  \label{rem:Steklovcorners}
  Similarly to the Dirichlet case, every Steklov
eigenfunction of a rectangle is entire-extendible. Indeed, separation
of variables gives a complete eigenbasis consisting of products of
trigonometric, hyperbolic, and possibly linear factors; see
\cite[Lemma~2.1]{GLPS19}. Each such product extends harmonically to
$\R^2$.
%We do not know whether there are nonrectangular bounded simply
%connected planar domains with corners for which all Steklov
%eigenfunctions are entire-extendible.
\end{remark}

Our first main result shows that generic (in an appropriate sense) real analytic domains do not admit even  a {\it single} entire-extendible nonconstant Steklov eigenfunction.
In order to state it we  need the following definition.
\begin{definition}\label{def:collar}
Let $\Omega$ be a bounded simply connected planar domain with real analytic
boundary, and let
\[
\Sigma_\rho=\{z\in\C:|\Im z|\le\rho\}, \,\, \rho>0.
\]
A \emph{boundary parametrization of $\Omega$ on $\Sigma_\rho$}
is a $2\pi$-periodic function $\gamma$, holomorphic on a neighbourhood of
$\Sigma_\rho$, whose restriction to $\R$ induces an orientation-preserving
bijection
\[
{ \R/2\pi\Z\longrightarrow\partial\Omega},
\]
with $\gamma'(t)\ne0$ for every $t\in\R$.
\end{definition}
 We also use the notation $\|\gamma\|_\rho= \sup _{z \in \Sigma_\rho} |\gamma(z)|$.
\begin{theorem}\label{thm:generic}
Let $\gamma$ be a boundary parametrization of an analytic domain
$\Omega$ on $\Sigma_\rho$. For every $\varepsilon>0$ there exists a boundary parametrization $\gamma_\varepsilon$ of an analytic domain
$\Omega_\varepsilon$ on $\Sigma_\rho$ such that
$\|\gamma_\varepsilon-\gamma\|_\rho<\varepsilon$ and $\Omega_\varepsilon$
has no nonconstant entire-extendible Steklov eigenfunctions.

Moreover, $\gamma_\varepsilon$ can be chosen so that there exists $\delta>0$
with the following property: if $\widetilde\gamma$ is a boundary parametrization on $\Sigma_\rho$ and
$\|\widetilde\gamma-\gamma_\varepsilon\|_\rho<\delta$, then the domain
bounded by $\widetilde\gamma(\R)$ has no nonconstant entire-extendible Steklov
eigenfunctions.
\end{theorem}
\begin{remark}
\label{remark:holes}
    If $\Omega$ is not simply connected, then it is easy to see that it cannot have nonconstant entire-extendible Steklov eigenfunctions. Indeed, let $H$ be a bounded connected component of ${ \mathbb{R}^2\setminus \overline{\Omega}}$. Let $u$ be an extendible eigenfunction with eigenvalue $\sigma$. Then, since the normal vector of $\partial H$ is opposite to that of $\partial \Omega$ we see that $\partial_n u =-\sigma u$ on $\partial H$, thus, integration by parts yields
 $$- \sigma \int_{\partial H} u ^2 = \int_{\partial H} u \partial _n u= \int_H |\nabla u|^2,$$ that is, $u$ is constant.
Note that in dimensions $n \ge 3$, a similar  argument
holds for domains with cavities, that is, those whose complements have a bounded connected component. Moreover, there exist domains without cavities  other than the ball admitting linear Steklov eigenfunctions.  Indeed, for  the torus given by $$T=\{(x,y,z)\in \mathbb{R}^3: (\sqrt{x^2+y^2}-1)^2+z^2<r^2\}, \, 0<r<1,$$ a straightforward computation shows that $z$ is a Steklov eigenfunction.
\end{remark}
Our second main result identifies conditions which rule out nonconstant
entire-extendible Steklov eigenfunctions. It is formulated in terms of the
Schwarz function of the boundary, developed systematically in \cite{Dav74, Shapiro1992, GuSh} and  central to the theory of quadrature domains \cite{AharonovShapiro1976}.

Recall that the {\it Schwarz function}  $S_\Gamma$ of an analytic curve
$\Gamma$ is the unique holomorphic function defined in a neighbourhood of $\Gamma$ such
that
\[
S_\Gamma(z)=\bar z,\qquad z\in\Gamma .
\]
Locally, if $\gamma$ is a biholomorphic parametrization mapping a real interval
{ onto an arc of $\Gamma$ (slightly abusing notation), then}
\[
S_\Gamma(z)=\gamma^\sh(\gamma^{-1}(z)),\qquad
f^\sh(z)=\overline{f(\bar z)}.
\]

The Schwarz function extends the Schwarz reflection principle to analytic curves in the following way: if $f$ is an analytic function defined on a side of $\Gamma_1$ and $f(\Gamma_1)\subset \Gamma_2$ for a certain analytic curve $\Gamma_2$, then the analytic function given by $S_{\Gamma_2}^\sh(f^\sh(S_{\Gamma_1}(z)))$ extends $f$ to the other side of $\Gamma_1$. We refer to~\cite{Dav74,Shapiro1992} for details.

For the sequel,  we note that several important geometric quantities of the curve
$\Gamma$ can be computed from $S$. For instance, since $S(z)=\bar z$ on $\Gamma$, differentiating with respect to arclength gives
\[
S'(z)\tau(z)=\overline{\tau(z)},
\]
where $\tau$ is the positively oriented unit tangent vector. Since $|\tau|=1$, this gives
\begin{equation}\label{eq:T2}
\tau(z)^2=\frac{1}{S'(z)}
\end{equation}
By \eqref{eq:T2}, the positively oriented unit tangent $\tau$ determines a
single-valued branch of $\sqrt{1/S'}$ along $\Gamma$, which extends
holomorphically to a sufficiently small neighbourhood of $\Gamma$.
The outward unit normal is therefore
\[
n(z)=-i\tau(z)=-i\sqrt{\frac{1}{S'(z)}}.
\]
{ Although $S$ is single-valued near $\Gamma$, its analytic continuation may have several branches. Our next result concerns such continuation branches.}
\begin{theorem}\label{theorem:specific}
    Let $\Om$ be a bounded simply connected planar domain with real analytic
    boundary $\Gamma$, and let $S$ be the Schwarz function of $\Gamma$.
    Suppose that, after a translation, a branch of $S$ obtained by analytic
    continuation from $\Gamma$ has one of the following forms in a sector
    { with vertex at $0$ in the complex plane} { (here $m,n,q$ are positive integers, and fractional powers and the logarithm are taken with fixed choices of branches in the sector).}
    \begin{itemize}
    \item[(i)] $S(z)=T(z^{1/q})$, where $q$ is even, $T$ is holomorphic
    near $0$, and $T'(0)\ne0$.
    \item[(ii)] $S(z)=T(z^{1/n})/z^{m/n}$, where $T$ is holomorphic
    near $0$, $T(0)\ne0$, $\gcd(m,n)=1$, and $(m,n)\ne(1,1)$.
    \item[(iii)] $S(z)=T(z^{1/n})$, where $T$ is holomorphic in a
    punctured neighbourhood of $0$ and has an essential singularity at $0$.
    \item[(iv)] $S$ has a simple pole at $0$, that is, $S(z)=T(z)/z$,
    where $T$ is holomorphic near $0$ and $T(0)\ne0$.
    \item[(v)] $S(z)=b\log z+M(z)$, where $b\ne0$ and $M$ is meromorphic near $0$.
    \end{itemize}
In cases \textup{(i)}--\textup{(iii)} and \textup{(v)}, every entire-extendible Steklov
eigenfunction of $\Om$ is constant. In case \textup{(iv)}, every
entire-extendible Steklov eigenfunction of $\Om$ is a harmonic polynomial.
Moreover, in case \textup{(iv)}, if all Steklov eigenfunctions of $\Om$
are entire-extendible, then $\Om$ is a disk.
    \end{theorem}
For the ellipse $x^2/a^2+y^2/b^2=1$, where $a>b>0$ and
$c^2=a^2-b^2$, the Schwarz function is
\[
S(z)=\frac{a^2+b^2}{c^2}z-\frac{2ab}{c^2}\sqrt{z^2-c^2},
\]
where the branch of the square root is chosen so that $\sqrt{z^2-c^2}\sim z$ at infinity. Its square-root branch points
at the foci $\pm c$ satisfy condition~\textup{(i)} of
Theorem~\ref{theorem:specific}. Thus we obtain the following  corollary.
\begin{corollary}\label{cor:ellipse}
If $\Om$ is an ellipse and has a nonconstant entire-extendible Steklov eigenfunction,
then $\Om$ is a disk.
\end{corollary}
{ We next prove a stronger version of Conjecture~\ref{conj:A} when the derivative of the Schwarz function admits a single-valued meromorphic continuation. This includes quadrature domains.}
Recall that $\Om$
is a (classical) {\it quadrature domain} (see \cite{Dav74}) if for all $f\in C(\overline\Om)\cap\Hol(\Om)$,
\[
\int_\Om f\,dA=\sum_{j=1}^{N}\sum_{k=0}^{m_j}a_{j,k}f^{(k)}(z_j),
\]
{ where $N\ge1$ and $m_j\ge0$ are integers, and the nodes $z_j\in\Om$ and coefficients $a_{j,k}\in\C$ are fixed independently of $f$.} Equivalently, $\Om$ is a quadrature domain if and
only if its Schwarz function is meromorphic { in $\Om$, cf.~\cite{Dav74} {and \cite{AharonovShapiro1976}}.}
\begin{theorem}\label{cor:quad}
{ Suppose that $S'$ admits a single-valued meromorphic continuation to $\Om$. If $\Om$ has a nonconstant entire-extendible Steklov eigenfunction, then $\Om$ is a disk.}
\end{theorem}
{ 
The hypothesis of Theorem~\ref{cor:quad} is equivalent to rationality of the derivative of a Riemann map $g:\mathbb D\to\Om$. Indeed, near the unit circle,
\[
S'(g(z))=-\frac{(g^\sh)'(1/z)}{z^2g'(z)}.
\]
If $g'$ is rational, this identity extends $S'$ meromorphically to $\Om$. Conversely, a meromorphic extension of $S'$ extends $g'$ meromorphically { to the exterior of the unit disk, including infinity}, so $g'$ is rational. In particular, { the theorem allows logarithmic singularities of $S$.}

Our last result concerning the Steklov problem shows that the disk is the only domain that admits harmonic conjugate pairs as eigenfunctions.
\begin{corollary}\label{cor:conjugate-pair}
If the real and imaginary parts of a nonconstant entire function
are Steklov eigenfunctions of $\Om$, then $\Om$ is a disk.
\end{corollary}

}
We conclude the introduction by revisiting the Dirichlet case. On a noncircular ellipse, every Dirichlet eigenfunction is entire-extendible, whereas no nonconstant Steklov eigenfunction is. Nevertheless, the two problems exhibit the same generic non-extendibility phenomenon.
\begin{theorem}\label{thm:dir-generic}
Let $\gamma$ be a boundary parametrization of an analytic domain
$\Omega$ on $\Sigma_\rho$. For every $\varepsilon>0$ there exists a boundary parametrization $\gamma_\varepsilon$ of an analytic domain
$\Omega_\varepsilon$ on $\Sigma_\rho$ such that
$\|\gamma_\varepsilon-\gamma\|_\rho<\varepsilon$ and $\Omega_\varepsilon$
has no entire-extendible Dirichlet eigenfunctions.

Moreover, $\gamma_\varepsilon$ can be chosen so that there exists $\delta>0$
with the following property: if $\widetilde\gamma$ is a boundary parametrization on $\Sigma_\rho$ and
$\|\widetilde\gamma-\gamma_\varepsilon\|_\rho<\delta$, then the domain
bounded by $\widetilde\gamma(\R)$ has no entire-extendible Dirichlet
eigenfunctions.
\end{theorem}

Thus, for each problem, the set of boundary parametrizations enclosing domains with
no nontrivial entire-extendible eigenfunctions contains an open dense
subset in the $\| \cdot \|_{\rho}$ norm. In the Dirichlet case, we also prove an
approximation result of a different kind: every analytic domain can be
approximated by domains with an entire-extendible first eigenfunction,
with the same first eigenvalue, after possibly decreasing the strip
width $\rho$, see Proposition~\ref{prop:densedirichlet}. The change of strip is
essential to the compatibility of these two statements.

The paper is organized as follows. Section~\ref{sec:polynomial} presents some examples and rigidity results.Section~\ref{sec:equiv} gives equivalent formulations of the Steklov boundary condition in terms of the Schwarz function and a boundary parametrization. Section~\ref{sec:generic} proves the Steklov genericity theorem. Section~\ref{sec:specific}  treats the singularities of the Schwarz function and proves the disk rigidity result when its derivative extends meromorphically into the domain.Finally, Section~\ref{sec:dirichlet} proves the Dirichlet genericity theorem and the approximation result for domains with an entire-extendible first Dirichlet eigenfunction.

\section{{ Examples and rigidity results}}\label{sec:polynomial}
We begin by showing that the existence of a single nonconstant linear Steklov eigenfunction forces a bounded simply connected planar domain with $C^2$ boundary to be a disk.
\begin{proposition}\label{prop:linear-disk}
A bounded simply connected planar domain with $C^2$ boundary admits a
nonconstant linear Steklov eigenfunction if and only if it is a disk.
\end{proposition}
\begin{proof}
After a rigid motion and multiplication by a nonzero constant, write
$u(x,y)=x$. Its eigenvalue satisfies $\sigma>0$. Parametrize the boundary
by positively oriented arclength, $\gamma(s)=(x(s),y(s))$, and let
$\kappa$ be its signed curvature, with the convention
$n'=\kappa\gamma'$. The boundary condition $n_x=\sigma x$ gives
\[
(\kappa-\sigma)x'=0.
\]
Thus $\kappa=\sigma$ wherever $x'\ne0$. On the interior of the set
$\{x'=0\}$, the boundary consists of vertical segments and $\kappa=0$.
At every remaining point we have $\kappa=\sigma$.
Consequently, the continuous function $\kappa$ takes values only in
$\{0,\sigma\}$. Since the boundary is connected and a closed regular
curve cannot have identically zero curvature, $\kappa\equiv\sigma$.
The boundary is therefore a circle. Conversely, on a disk of radius
$r$ centred at $(x_0,y_0)$, the functions $x-x_0$ and $y-y_0$ are
Steklov eigenfunctions with eigenvalue $1/r$.
\end{proof}
\begin{remark}
The $C^2$ assumption cannot be replaced by $C^{1,1}$. For $L,r>0$,
consider the stadium domain
\[
\Omega_{L,r}=\{(x,y):\dist((x,y),[-L,L]\times\{0\})<r\}.
\]
On its horizontal sides $y=\pm r$, the normal component is
$n_y=\pm1=y/r$. On the semicircular caps, whose centres are
$(\pm L,0)$, one also has $n_y=y/r$. Hence $u(x,y)=y$ is a Steklov
eigenfunction with $\sigma=1/r$.
\end{remark}
Proposition \ref{prop:linear-disk} does not extend to polynomial Steklov eigenfunctions of arbitrary degree.
\begin{proposition}
\label{th:conjectureAfalse}
        For $\varepsilon\neq 0$ small enough, there is a strictly convex analytic domain which is not a disk for which $\Re (z + \varepsilon z^3)$ is a Steklov eigenfunction.
\end{proposition}
\begin{proof}
For a real-valued $2\pi$-periodic function $h$, set
\begin{equation}\label{eq:support-param}
\gamma_h(\theta):=\bigl(h(\theta)+ih'(\theta)\bigr)e^{i\theta}.
\end{equation}
Since
\[
\gamma_h'(\theta)=i\bigl(h(\theta)+h''(\theta)\bigr)e^{i\theta},
\]
whenever $h+h''>0$, the curve $\gamma_h$ is regular, its unit tangent vector
$ie^{i\theta}$ turns monotonically by a
total angle $2\pi$, and its curvature
$1/(h+h'')$ is positive. A closed $C^2$ curve with positive curvature and total turning
$2\pi$ is a simple, closed, strictly convex curve. Thus $\gamma_h$ is a positively oriented
strictly convex Jordan curve, its outward unit normal at $\gamma_h(\theta)$ is
$e^{i\theta}$.

Fix
\[
P_\varepsilon(z):=z+\varepsilon z^3,
\qquad
u_\varepsilon:=\Re P_\varepsilon.
\]
We seek $h$ for which $u_\varepsilon$ is a Steklov eigenfunction with eigenvalue $1$
on the domain bounded by $\gamma_h$. Since
\[
\partial_n u_\varepsilon(\gamma_h(\theta))
 =\Re\left(P_\varepsilon'(\gamma_h(\theta))e^{i\theta}\right),
\]
the boundary condition $\partial_n u_\varepsilon=u_\varepsilon$ is equivalent to
\begin{equation}\label{eq:F-counterexample}
F(\varepsilon,h)(\theta):=
\Re\left(e^{i\theta}+3\varepsilon e^{i\theta}\gamma_h(\theta)^2
-\gamma_h(\theta)-\varepsilon\gamma_h(\theta)^3\right)=0.
\end{equation}

We solve \eqref{eq:F-counterexample} by the implicit function theorem. Let
\[
X:=\left\{h(\theta)=\sum_{n=0}^\infty c_n\sin^{2n}\theta:
 c_n\in\mathbb R,
 \ \|h\|_X:=\sum_{n=0}^\infty |c_n|(n+1)2^n<\infty\right\},
\]
\[
Y:=\left\{g(\theta)=\cos\theta\sum_{n=0}^\infty c_n\sin^{2n}\theta:
 c_n\in\mathbb R,
 \ \|g\|_Y:=\sum_{n=0}^\infty |c_n|2^n<\infty\right\},
\]
and introduce the auxiliary space
\[
Z:=\left\{g(\theta)=\sum_{n=0}^\infty c_n\sin^{2n}\theta:
 c_n\in\mathbb R,
 \ \|g\|_Z:=\sum_{n=0}^\infty |c_n|2^n<\infty\right\}.
\]
Writing $s=\sin^2\theta$, an element of $Z$ is a power series in $s$ converging absolutely
on $|s|\le2$, so its coefficients are uniquely determined and the norms are well defined.
Since the weight $2^n$ is multiplicative, the Cauchy product gives
$\|g_1g_2\|_Z\le\|g_1\|_Z\|g_2\|_Z$, so $Z$ is a Banach algebra. Clearly
$X\hookrightarrow Z$, and multiplication by $\cos\theta$ is an isometry of $Z$ onto $Y$.

For $h=\sum_{n\ge0}c_n\sin^{2n}\theta\in X$, define
\[
F_1(h):=2\sum_{n=1}^\infty n c_n\sin^{2n-2}\theta .
\]
Then $\|F_1(h)\|_Z=\sum_{n\ge1}n|c_n|2^n\le\|h\|_X$, so $F_1:X\to Z$ is bounded and
linear, and differentiating term by term gives
\[
h'=\sin\theta\cos\theta\,F_1(h).
\]
Set
\[
F_2(h):=F_1(h)^2\sin^2\theta\cos^2\theta=(h')^2.
\]
Since $\sin^2\theta\cos^2\theta=s-s^2\in Z$, $F_2$ is the composition of the bounded
linear map $F_1$ with squaring in the Banach algebra $Z$ and multiplication by a fixed
element of $Z$. Hence $F_2:X\to Z$ is a bounded quadratic map, and in particular smooth.
{ The following identities therefore show that $F:\mathbb R\times X\to Y$ is continuously differentiable:}
\[
\Re\gamma_h(\theta)
=\cos\theta\left(h-\sin^2\theta F_1(h)\right),
\]
\begin{align*}
\Re\left(e^{i\theta}\gamma_h(\theta)^2\right)
&=\cos\theta\left((1-4\sin^2\theta)(h^2-F_2(h))\right.\\
&\hspace{35mm}\left.{}+2\sin^2\theta\,hF_1(h)(4\sin^2\theta-3)\right),
\end{align*}
and
\begin{align*}
\Re\left(\gamma_h(\theta)^3\right)
&=\cos\theta\left((1-4\sin^2\theta)(h^3-3hF_2(h))\right.\\
&\hspace{24mm}\left.{}+\sin^2\theta(4\sin^2\theta-3)
\bigl(3h^2F_1(h)-F_1(h)F_2(h)\bigr)\right),
\end{align*}
together with $\Re e^{i\theta}=\cos\theta\in Y$.

{ Note that $F(0,1)=0$.} If
$f(\theta)=\sum_{n=0}^\infty f_n\sin^{2n}\theta$, then
\begin{equation}\label{eq:linearization-counterexample}
D_hF(0,1)f
=-\cos\theta\,f+\sin\theta\,f'
=\cos\theta\sum_{n=0}^\infty(2n-1)f_n\sin^{2n}\theta.
\end{equation}
Since $\tfrac12(n+1)\le|2n-1|\le2(n+1)$ for all $n\ge0$, this is a bounded isomorphism
$X\to Y$, with inverse given by dividing the $n$-th coefficient by $2n-1$.  { The implicit function}
{ theorem therefore yields the existence of $\varepsilon_0>0$ and a $C^1$ curve}
\[
(-\varepsilon_0,\varepsilon_0)\ni\varepsilon\longmapsto h_\varepsilon\in X
\]
such that
\begin{equation}\label{eq:heps-definition}
h_0=1,
\qquad
F(\varepsilon,h_\varepsilon)=0,
\qquad
\|h_\varepsilon-1\|_X\longrightarrow0
\quad\text{as }\varepsilon\to0.
\end{equation}
We now define
\[
\gamma_\varepsilon:=\gamma_{h_\varepsilon}
\]
and let $\Omega_\varepsilon$ be the domain enclosed by $\gamma_\varepsilon$.

It remains to check the geometric assertions. Direct differentiation gives
\[
\|\sin^{2n}\theta\|_{C^2(\R/2\pi\Z)}\le C(n+1)^2.
\]
Since $n+1\le 2^n$ for $n\ge0$, it follows that
\[
\|h\|_{C^2}
\le C\sum_{n\ge0}|c_n|(n+1)^2
\le C\sum_{n\ge0}|c_n|(n+1)2^n
=C\|h\|_X.
\]
Thus $X$ embeds continuously into $C^2$.

Applying this to $h_\varepsilon-1$ and using
$\|h_\varepsilon-1\|_X\to0$, we obtain
\[
\|h_\varepsilon-1\|_{C^2}\longrightarrow0.
\]
In particular,
\[
\begin{aligned}
\|(h_\varepsilon+h_\varepsilon'')-1\|_{L^\infty}
&\le \|h_\varepsilon-1\|_{L^\infty}
   +\|h_\varepsilon''\|_{L^\infty}\\
&\le 2\|h_\varepsilon-1\|_{C^2}\longrightarrow0.
\end{aligned}
\]
Hence $h_\varepsilon+h_\varepsilon''\to1$ uniformly, and therefore
$h_\varepsilon+h_\varepsilon''>0$ for all sufficiently small $|\varepsilon|$.
By the first paragraph of the proof, $\gamma_\varepsilon$ is then a strictly convex
Jordan curve with outward normal $e^{i\theta}$ at $\gamma_\varepsilon(\theta)$ and, in
particular, $\Omega_\varepsilon$ is convex, hence simply connected.

Moreover, every element of $X$ extends holomorphically to a fixed strip around the
real axis. Consequently, $\gamma_\varepsilon$ is real analytic and, since
$\gamma_\varepsilon'\neq0$ on $\R$, so is $\partial\Omega_\varepsilon$.
Equations \eqref{eq:F-counterexample} and \eqref{eq:heps-definition} show
that $u_\varepsilon=\Re(z+\varepsilon z^3)$ is a Steklov eigenfunction
on $\Omega_\varepsilon$ with eigenvalue $1$.

Finally, $\Omega_\varepsilon$ is not a disk for $\varepsilon\neq0$. Every $h\in X$ is
$\pi$-periodic, so $\gamma_h(\theta+\pi)=-\gamma_h(\theta)$ and $\Omega_\varepsilon$ is
symmetric under $z\mapsto-z$. If $\Omega_\varepsilon$ were a disk, it would therefore be
centered at the origin, say of radius $R$. On such a disk, $\Re z$ and $\Re z^3$ are
Steklov eigenfunctions with the distinct eigenvalues $1/R$ and $3/R$, so
$u_\varepsilon=\Re z+\varepsilon\Re z^3$ is not a Steklov eigenfunction when
$\varepsilon\neq0$. This contradicts the previous paragraph.
\end{proof}
\begin{remark}
    One can show that the Schwarz function of the domain in Proposition~\ref{th:conjectureAfalse} has a simple pole. Therefore,  a single nonconstant entire-extendible eigenfunction is not sufficient for the disk rigidity conclusion  in case (iv) of Theorem~\ref{theorem:specific}.

\end{remark}
{
\begin{example}\label{prop:weighted-entire}
The conclusion of Corollary~\ref{cor:ellipse} fails for weighted Steklov problems.
Let $\Omega=\{(x,y):x^2/A^2+y^2/B^2<1\}$, where $A>B>0$, and set
$c=\sqrt{A^2-B^2}$ and $\mu_0=\operatorname{arctanh}(B/A)$.
For the problem
\[
\Delta u=0\quad\text{in }\Omega,\qquad
\partial_nu=\sigma\rho u\quad\text{on }\partial\Omega,
\qquad \rho(z)=|z^2-c^2|^{-1/2},
\]
every eigenfunction is a harmonic polynomial. Besides constants, a complete set is
\[
\begin{array}{ll}
\Re T_k(z/c), & \sigma=k\tanh(k\mu_0),\\
\Im T_k(z/c), & \sigma=k\coth(k\mu_0),
\end{array}
\qquad k\ge1,
\]
where $T_k$ is the Chebyshev polynomial of the first kind.
Indeed, in elliptic coordinates $z=c\cosh(\mu+i\nu)$, the boundary is $\mu=\mu_0$,
and $\partial_n=\rho\partial_\mu$, so the boundary condition becomes
$\partial_\mu u=\sigma u$.
The identity $T_k(\cosh\xi)=\cosh(k\xi)$ verifies the eigenvalue formulas.
The boundary traces are nonzero multiples of $\cos(k\nu)$ and $\sin(k\nu)$;
together with constants, they are complete in $L^2(\partial\Omega,\rho\,ds)$ since
$\rho\,ds=d\nu$. Both eigenvalue sequences tend to infinity, so every eigenfunction
is a finite linear combination of these harmonic polynomials.
\end{example}

}
\section{Steklov eigenvalue problem via the Schwarz function}\label{sec:equiv}

In this section we obtain two reformulations of the Steklov problem
\eqref{eq:steklov}, which are useful in order to study the behaviour of Steklov
eigenfunctions outside $\Om$.

Before doing so, we recall the notation
\[
F^\sh(z)=\overline{F(\bar z)},
\]
and note that if $F$ is entire, then $F^\sh$ is also entire.

We shall use the boundary condition in the equivalent form
\begin{equation}\label{eq:bc}
u+\lambda\,\partial_n u=0\quad\text{on }\Gamma,
\end{equation}
where $\lambda\ne0$. With the outward normal convention in \eqref{eq:steklov}, one has
$\lambda=-1/\sigma$ for positive eigenvalues. The orientation of the normal and the branch of the square root are fixed as in the discussion following \eqref{eq:T2}.
We now reformulate \eqref{eq:steklov} in terms of the Schwarz function
of the domain.

\begin{lemma}\label{lem:schwarz}
Let $\Omega$ be a bounded simply connected planar domain with real analytic boundary $\Gamma$. Let $u=\Re\Phi$, where $\Phi$ is holomorphic on a neighbourhood of $\overline\Om$. Then
$u$ satisfies \eqref{eq:bc} if and only if, near $\Gamma$,
\begin{equation}\label{eq:S}
\Phi(z)-\frac{\lambda i}{\sqrt{S'(z)}}\Phi'(z)+\Phi^\sh(S(z))
+\lambda i\sqrt{S'(z)}\,(\Phi')^\sh(S(z))=0 .
\end{equation}
Consequently \eqref{eq:S} holds, by analytic continuation, on every branch on which the
terms are defined.
\end{lemma}

\begin{proof}
With the branch fixed as in the discussion following \eqref{eq:T2},
the outward unit normal satisfies
\[
n=-\frac{i}{\sqrt{S'}},\qquad \frac1n=i\sqrt{S'}.
\]
On $\Gamma$,
\[
\Phi^\sh(S(z))=\Phi^\sh(\bar{z})=\overline{\Phi(z)},
\]
so
\begin{equation*}
2u(z)=\Phi(z)+\Phi^\sh(S(z)).
\end{equation*}
Finally, noting that $\nabla u = \overline{\Phi'}$, we deduce that
\begin{align*}
2\partial_nu
&=2\Re\big(\Phi'(z)n(z)\big)\\
&=\Phi'(z)n(z)+\frac1{n(z)}(\Phi')^\sh(S(z))\\
&=-\frac{i}{\sqrt{S'(z)}}\Phi'(z)
+i\sqrt{S'(z)}\,(\Phi')^\sh(S(z)).
\end{align*}
Together with the formula for $2u$, this shows that
$u+\lambda\partial_nu=0$ is equivalent to \eqref{eq:S}.

The final assertion follows from analytic continuation.
\end{proof}

Second, we also reformulate \eqref{eq:steklov} in terms of the
parametrization of the boundary of the domain.

\begin{lemma}\label{lem:collar}
Let $\Omega$ be a bounded simply connected planar domain with real analytic boundary $\Gamma$, and  let $\gamma$ be a boundary parametrization of $\Omega$.
Let $u=\Re\Phi$, where $\Phi$ is holomorphic on a neighbourhood of $\overline\Om$. Then
$u$ satisfies \eqref{eq:bc} if and only if, for $s$ near $\R$,
\begin{equation}\label{eq:E}
\Phi(\gamma(s))-\frac{\lambda i}{\sqrt{E(s)}}\Phi'(\gamma(s))+\Phi^\sh(\gamma^\sh(s))
+\lambda i\sqrt{E(s)}\,(\Phi')^\sh(\gamma^\sh(s))=0,
\end{equation}
where $E=(\gamma^\sh)'/\gamma'$.

Consequently \eqref{eq:E} holds, by analytic continuation, on every branch on which the
terms are defined.
\end{lemma}

\begin{proof}
The proof follows similarly, using the identities $S(\gamma(s))=\gamma^\sh(s)$,
$S'(\gamma(s))=E(s)$ for $s\in\R$, and the fact that the outward normal vector to $\Gamma$ at the point
$\gamma(s)$ is given by $-i\gamma'(s)/\sqrt{\gamma'(s)(\gamma^\sh)'(s)}$.
\end{proof}

We shall repeatedly use the following elementary observations.

\begin{lemma}\label{lem:Ssqrt}
Suppose that a nonconstant entire-extendible Steklov eigenfunction exists. Let $U$ be a
connected open set intersecting $\Gamma$ on which $S$ has a meromorphic extension. Then
$\sqrt{S'}$ is single-valued on $U\setminus S^{-1}(\infty)$. In particular,
all zeros and poles of $S'$ in $U$ have even order.
\end{lemma}

\begin{proof}
If two continuations of $\sqrt{S'}$ differ by sign on an overlap, then since \eqref{eq:S}
holds for both branches, adding the two identities gives
\[
\Phi(z)+\Phi^\sh(S(z))=0 .
\]
On $\Gamma$ this is $2u=0$, hence by the maximum principle $u\equiv0$ in $\Om$, a contradiction.

\end{proof}

Similarly,

\begin{lemma}\label{lem:Esqrt}
Suppose that a nonconstant entire-extendible Steklov eigenfunction exists. Let $\gamma$
be a boundary parametrization of $\Om$. Let $U$ be a connected open set
intersecting $\R$ on which $\gamma$ and $\gamma^\sh$ have meromorphic extensions. Then
$\sqrt{E}$ is single-valued on $U$. In particular, zeros and poles of
$E=(\gamma^\sh)'/\gamma'$ on such a region have even order.
\end{lemma}

\begin{proof}
Write $u=\Re\Phi$ with $\Phi$ entire, and continue the boundary branch of
$\sqrt E$ along paths avoiding the poles of $\gamma,\gamma^\sh$ and the zeros and
poles of $E$. If continuation around a loop changed its sign, \eqref{eq:E} would
hold near the base point with both signs of $\sqrt E$. Adding the identities gives
\[
\Phi(\gamma(s))+\Phi^\sh(\gamma^\sh(s))=0.
\]
Continue this identity back to the real axis. There it says
$2u(\gamma(s))=0$; real analyticity propagates this equality around $\Gamma$,
and the maximum principle gives $u\equiv0$, a contradiction. Thus $\sqrt{E}$ is single-valued.
\end{proof}

{ \section{Generic non-extendibility}\label{sec:generic}
We are now in a position to prove Theorem~\ref{thm:generic}.}

\begin{proof}[Proof of Theorem \ref{thm:generic}]
Note that by Lemma \ref{lem:Esqrt}, the non-extendibility property for some
$\widetilde\gamma$ is a consequence of the existence of $s_0$ with $0<\Im s_0<\rho$,
\begin{equation}\label{eq:crit}
\widetilde\gamma'(s_0)=0,\qquad \widetilde\gamma''(s_0)\ne0,\qquad
(\widetilde\gamma^\sh)'(s_0)\ne0 .
\end{equation}
Indeed, \eqref{eq:crit} says exactly that $E=(\widetilde\gamma^\sh)'/
\widetilde\gamma'$ has a pole of order one at $s_0$, which is odd, and the interior of $\Sigma_\rho$ is
a connected open set intersecting $\R$ on which $\widetilde\gamma$ and
$\widetilde\gamma^\sh$ are holomorphic; so Lemma \ref{lem:Esqrt} applies.

Thus, the result follows if we show that for any $\gamma$ there is $\widetilde\gamma$
satisfying \eqref{eq:crit} and $\|\gamma-\widetilde\gamma\|_\rho<\varepsilon$. Indeed,
by Rouch\'e's theorem, a simple zero of $\gamma'$ in the  strip persists under
sufficiently small holomorphic perturbations, and the remaining nonvanishing conditions
are open.

It remains to show the existence of \eqref{eq:crit}. Since $\gamma'$ and
$(\gamma^\sh)'$ are holomorphic and not identically zero, their zero sets are discrete.
Fix therefore a point $x_*\in\R$ and a constant $c>0$ such that
\[
|\gamma'(x_*+i\rho)|\ge 2c,\qquad |(\gamma^\sh)'(x_*+i\rho)|\ge 2c .
\]
By continuity there is $N_0$ such that, for every $N\ge N_0$, the point
\[
s_N=x_*+i\eta_N,\qquad \eta_N=\rho-\frac1N,
\]
satisfies $|\gamma'(s_N)|\ge c$ and $|(\gamma^\sh)'(s_N)|\ge c$.

Put
\[
h_N(s)=A_Ne^{-iN(s-x_*)} \mbox{ and } \widetilde{\gamma}=\gamma +h_N,
\]
where we choose $A_N$ so that $(\gamma+h_N)'(s_N)=0$. Since
\[
h_N'(s)=-iNA_Ne^{-iN(s-x_*)},
\]
we take
\[
A_N=\frac{\gamma'(s_N)}{iNe^{-iN(s_N-x_*)}} .
\]
Because $|e^{-iN(s_N-x_*)}|=e^{N\eta_N}$ and $\gamma'$ is bounded on
$\Sigma_\rho$, we have
\[
|A_N|\le C\frac{e^{-N\eta_N}}{N}\le C\frac{e^{-N\rho}}{N} .
\]
For $s\in\Sigma_\rho$, $|e^{-iN(s-x_*)}|\le e^{N\rho}$; hence
\[\|\gamma- \widetilde{\gamma}\|_\rho=
\|h_N\|_\rho\le\frac{C}{N} .
\]
On the real line, $h_N$ and $h_N'$ satisfy
\[
|h_N(x)|+|h_N'(x)|\le Ce^{-N\rho},\qquad x\in\R,
\]
so for $N$ large, $\widetilde{\gamma}(\mathbb{R})$ remains a positively oriented Jordan curve.

At $s_N$,
\[
(\gamma+h_N)''(s_N)=\gamma''(s_N)+iN\gamma'(s_N),
\]
which is nonzero for $N$ large, since $|iN\gamma'(s_N)|\ge cN$ while $\gamma''$ is
bounded on $\Sigma_{\rho}$. Moreover $(h_N^\sh)'(s_N)$ is small, of modulus
$N|A_N|e^{-N\eta_N}\le Ce^{-2N\eta_N}$, so
\[
((\gamma+h_N)^\sh)'(s_N)=(\gamma^\sh)'(s_N)+o(1)\ne0
\]
for $N$ large, again by the uniform lower bound $|(\gamma^\sh)'(s_N)|\ge c$. Thus
$\widetilde\gamma$ satisfies \eqref{eq:crit}.
\end{proof}

\section{{ Non-extendibility via singularities of the Schwarz function}}\label{sec:specific}

{ We now prove Theorem~\ref{theorem:specific} and Corollary~\ref{cor:ellipse}, followed by Theorem~\ref{cor:quad} and Corollary~\ref{cor:conjugate-pair}.} Throughout this section, a \emph{branch of the Schwarz function} means a branch
obtained by analytic continuation of $S$ from $\Gamma$. By Lemma \ref{lem:schwarz}, the
identity \eqref{eq:S} is then available on such a branch, with $\sqrt{S'}$ continued
along the same path.

\subsection{Even-degree branch points}
\begin{proof}[{ Proof of Theorem~\ref{theorem:specific}, part~(i)}]
Suppose that $u=\Re\Phi$ is a nonconstant entire-extendible
Steklov eigenfunction.
Set
\[
z=w^{2q}.
\]
Then
\[
S(w^{2q})=T(w^2).
\]
Furthermore,
\[
S'(z)=\frac1q T'(z^{1/q})z^{1/q-1},
\]
so
\[
S'(w^{2q})=\frac1q T'(w^2)w^{2-2q}.
\]
Since $T'(0)\ne0$, there is a holomorphic function $V$, with $V(0)\ne0$, such that
\begin{equation}\label{eq:V}
\sqrt{S'(w^{2q})}=\frac{V(w^2)}{w^{q-1}} .
\end{equation}
Note that the substitution $z=w^{2q}$ has been chosen so that all four terms of
\eqref{eq:S} become single-valued on a punctured neighbourhood of $w=0$. The identity below, valid a priori on the preimage of the sector,
therefore propagates by analytic continuation to a full punctured neighbourhood of
$w=0$.
Substitution into \eqref{eq:S} gives, in a punctured neighbourhood of $w=0$,
\begin{equation}\label{eq:evenid}
0=\Phi(w^{2q})-\frac{\lambda i\,w^{q-1}}{V(w^2)}\Phi'(w^{2q})+\Phi^\sh(T(w^2))
+\frac{\lambda i\,V(w^2)}{w^{q-1}}(\Phi')^\sh(T(w^2)).
\end{equation}
This is an identity of Laurent series. The non-derivative part
\[
\Phi(w^{2q})+\Phi^\sh(T(w^2))
\]
is even in $w$. Since $q$ is even, $q-1$ is odd, and the derivative part is odd in $w$.
Hence the even and odd parts of \eqref{eq:evenid} vanish separately. Therefore
\[
\Phi(w^{2q})+\Phi^\sh(T(w^2))=0 .
\]
Returning to $z$ gives
\[
\Phi(z)+\Phi^\sh(S(z))=0 .
\]
On the boundary this is $2u=0$, so $u\equiv0$ in $\Om$ by the maximum principle. Thus a nonconstant entire-extendible Steklov eigenfunction cannot occur.
\end{proof}

\begin{proof}[Proof of Corollary \ref{cor:ellipse}]
For a non-circular ellipse the Schwarz function has square-root branch points at the
foci. Equivalently, near each focus it has the form
\[
S(z)=T((z-a)^{1/2}),\qquad T'(0)\ne0 .
\]
Thus, item (i) in Theorem~\ref{theorem:specific} rules out nonconstant entire-extendible
Steklov eigenfunctions. The remaining ellipse is the disk.
\end{proof}

\subsection{Puiseux poles}

We next analyze pole-type singularities expressed in a fractional-power
coordinate. Such expansions originate in Puiseux's work on algebraic
functions~\cite{Puiseux1850}. We show that a nonconstant entire-extendible
Steklov eigenfunction can occur only when the pole is ordinary and simple.

\begin{proof}[{ Proof of Theorem~\ref{theorem:specific}, part~(ii)}]
Let $u=\Re\Phi$ be a nonconstant entire-extendible Steklov eigenfunction. Recall that by
\eqref{eq:S}, we have, in a sector with vertex $0$,
\[
\Phi(z)-\frac{\lambda i}{\sqrt{S'(z)}}\Phi'(z)+\Phi^\sh(S(z))
+\lambda i\sqrt{S'(z)}(\Phi')^\sh(S(z))=0 .
\]
Here by using the change of variable $z\mapsto z^n$, and noting that
$S'(z^n)=\frac{U(z)}{z^{m+n}}$, where $U=\frac1n\big(zT'(z)-mT(z)\big)$ and $U(0)=-\frac mn T(0)\ne0$, we deduce that in every slit
neighbourhood of $0$,
\begin{equation}\label{eq:puiseuxid}
\Phi(z^n)-\frac{\lambda i}{\sqrt{U(z)/z^{m+n}}}\Phi'(z^n)
+\Phi^\sh(T(z)/z^m)+\lambda i\sqrt{U(z)/z^{m+n}}\,(\Phi')^\sh(T(z)/z^m)=0 .
\end{equation}

If $m+n$ is odd, continuation once around $0$ changes the sign
of the square root in \eqref{eq:puiseuxid}, while leaving its other
factors unchanged. Adding the two identities gives
$\Phi(z^n)+\Phi^\sh(T(z)/z^m)=0$. Continuing back to $\Gamma$ gives
$2u=0$, a contradiction. We may therefore assume that $m+n$ is even
and fix a single-valued branch of $\sqrt{U(z)/z^{m+n}}$.

Thus, we conclude that
\begin{equation}\label{eq:F}
F(z):=\Phi^\sh(T(z)/z^m)+\lambda i\sqrt{U(z)/z^{m+n}}\,(\Phi')^\sh(T(z)/z^m)
\end{equation}
is bounded on a neighbourhood of the origin (the first two terms of
\eqref{eq:puiseuxid} are bounded, since $\Phi$ and $\Phi'$ are entire and
$1/\sqrt{U(z)/z^{m+n}}=O(|z|^{(m+n)/2})$).

Since the image under $T(z)/z^m$ of the neighbourhood of the
origin contains a neighbourhood of $\infty$, from the boundedness of $F$ we
deduce that for $|w|\ge R$, with $R$ large enough,
\[
|(\Phi^\sh)'(w)|\le C\frac{1+|\Phi^\sh(w)|}{|w|^{\frac{m+n}{2m}}} .
\]
As a consequence, on each ray,
\begin{equation}\label{eq:ray}
|\Phi^\sh(re^{i\theta})|\le|\Phi^\sh(Re^{i\theta})|
+C\int_R^r\frac{1+|\Phi^\sh(te^{i\theta})|}{t^{\frac{m+n}{2m}}}\,dt .
\end{equation}
First suppose $n>m$. { { We apply Gronwall's inequality~\cite[Lemma~2.7]{Teschl2012}.}} Thus, from
\eqref{eq:ray} we conclude that if $m+n>2m$, then $\Phi^\sh$ is bounded
outside of a large disk, and hence a constant by Liouville's theorem.

Second, suppose $m>n$. For large $w$, the equation
\[
\frac{T(z)}{z^m}=w
\]
has $m$ distinct solutions $z_0,\dots,z_{m-1}$ belonging to a neighbourhood of the origin. If
$\omega_k=e^{2\pi ik/m}$, they may be numbered so that
\[
z_k=\omega_k\Big(\frac{T(0)}{w}\Big)^{1/m}\big(1+O(|w|^{-1/m})\big),
\]
where one branch of the $m$-th root is fixed. Next, from the boundedness of $F$ we have
\[
F(z_0)-F(z_1)=\lambda i(\Phi^\sh)'(w)\Big(\sqrt{U(z_0)/z_0^{m+n}}
-\sqrt{U(z_1)/z_1^{m+n}}\Big)=O(1).
\]
Set $A(w):=\sqrt{U(z_0)/z_0^{m+n}}$.
Using the single-valued square-root branch fixed above and the chosen
numbering of the $z_k$, we obtain
\[
\sqrt{U(z_k)/z_k^{m+n}}
=A(w)e^{-\pi ik(m+n)/m}\big(1+o(1)\big).
\]
Since $U(0)\ne0$, there is a constant $c>0$ such that
\[
|A(w)|\ge c|w|^{(m+n)/(2m)}
\]
for all sufficiently large $|w|$.
Consequently,
\[
(\Phi^\sh)'(w)|w|^{\frac{m+n}{2m}}
\Big(1-e^{-\pi i(m+n)/m}\Big)=O(1).
\]
The factor in parentheses is nonzero because $m>n\ge1$ implies
$1<(m+n)/m<2$.
That is,
\[
(\Phi^\sh)'(w)=O\big(|w|^{-\frac{m+n}{2m}}\big),
\]
which by Liouville's theorem implies that $\Phi^\sh$ is constant.
\end{proof}

We now treat an ordinary simple pole on a continuation branch.

\begin{proof}[{ Proof of Theorem~\ref{theorem:specific}, part~(iv)}]
The derivation of \eqref{eq:ray} also applies when $m=n=1$.
For $m=n=1$, the exponent $(m+n)/(2m)$ in \eqref{eq:ray} equals $1$. Gronwall's inequality therefore gives
\[
|\Phi^\sh(w)|\le C'|w|^K,
\]
so $\Phi$ is a polynomial. Thus, $u$ is the real part of a polynomial $P$. Moreover, from \eqref{eq:F} we
have that, recalling that $S'(z)=\frac{U(z)}{z^2}$ with $U=zT'-T$ and
$U(0)=-T(0)=:-c\ne0$,
\[
F_P(z)=P^\sh(T(z)/z)+\lambda i\frac{\sqrt{U(z)}}{z}(P^\sh)'(T(z)/z)
\]
is bounded on a neighbourhood of the origin. Here $\sqrt U$ denotes the branch
inherited from the branch of $\sqrt{S'}$ fixed in \eqref{eq:S}; we set
$\mu:=\sqrt{U(0)}$, so that $\mu^2=-c$.

First, we relate the degree of $P$ with $\lambda$. Suppose $P$ has degree $D\ge1$ with
leading coefficient $c_D$, and write $w=T(z)/z$, so that $w=c/z\,(1+o(1))$ as
$z\to0$. Then
\[
P^\sh(w)=\overline{c_D}\,c^{D}z^{-D}(1+o(1)),\qquad
\frac{\sqrt{U(z)}}{z}(P^\sh)'(w)=\mu D\,\overline{c_D}\,c^{D-1}z^{-D}(1+o(1)),
\]
so that the leading part of $F_P$ is
\[
z^{-D}\,\overline{c_D}\,c^{D-1}\big(c+\lambda i\mu D\big)(1+o(1)) .
\]
Since $F_P$ is bounded and $c_D\ne0$, this forces
\begin{equation}\label{eq:degrel}
c+\lambda i\mu D=0,\qquad\text{that is,}\qquad \mu=\frac{ic}{\lambda D} .
\end{equation}
Squaring and using $\mu^2=-c$ we obtain
 \begin{equation}
\label{eq:forlater}
   c=\lambda^2D^2 , c=T(0)>0 \mbox{ and } \mu=-i \sqrt{c}
\end{equation} As a consequence, the positive Steklov eigenvalue $\sigma=|\lambda|^{-1}$
belongs to $\frac{1}{\sqrt c}\N$, and, for a fixed eigenvalue, all nonconstant
eigenfunctions are polynomials of the same degree $D=\sigma\sqrt c$.

Second, we show that if $u=\Re P$ and $v=\Re Q$ are linearly independent eigenfunctions
with the same eigenvalue, then there is a polynomial $R$ of degree $D$ such that both
$\Re R$ and $\Im R$ are Steklov eigenfunctions for that eigenvalue.

Indeed, if $P$ and $Q$ are two such polynomials of degree $D$, choose $c_1\in\C$ so that
$P-c_1Q$ has degree $d<D$. Since $F_{P-c_1Q}=F_P-\overline{c_1}\,F_Q$
is still bounded (the map $P\mapsto F_P$ is conjugate-linear), if $d\ge1$ then, by the
computation above applied to $P-c_1Q$, its leading coefficient would have to satisfy
$c+\lambda i\mu d=0$; but by \eqref{eq:degrel}, $c+\lambda i\mu d=\lambda i\mu(d-D)
\ne0$. Hence $d=0$, that is
\[
P=c_1Q+c',\qquad c'\in\C .
\]
Write $c_1=\alpha+i\beta$ with $\alpha,\beta\in\R$. If $\beta=0$, then
$u=\alpha v+\Re c'$; applying $\partial_n u=\sigma u$ and $\partial_n v=\sigma v$ gives
$\sigma\Re c'=0$, so $\Re c'=0$ and $u=\alpha v$, contradicting linear independence.
Hence $\beta\ne0$. Now
\[
u=\Re(c_1Q)+\Re c'=\alpha v-\beta\Im Q+\Re c',
\]
and subtracting $\sigma$ times this identity from $\partial_n u=\sigma u$, using
$\partial_n v=\sigma v$, gives
\[
\partial_n\Big(\Im Q-\frac{\Re c'}{\beta}\Big)
=\sigma\Big(\Im Q-\frac{\Re c'}{\beta}\Big).
\]
Therefore $R:=Q-i\frac{\Re c'}{\beta}$ is a polynomial of degree $D$ whose real part
$\Re R=v$ and imaginary part $\Im R=\Im Q-\frac{\Re c'}{\beta}$ are both Steklov
eigenfunctions with eigenvalue $\sigma$.

Now, suppose that a positive eigenvalue has two linearly independent
real entire-extendible eigenfunctions. By the second step there is a polynomial
$R$ of degree $D$ whose real and imaginary parts satisfy the same Steklov boundary
condition. Hence the complex function $R$ satisfies
\begin{equation}\label{eq:complexbc}
R+\lambda\,\partial_n R=0\quad\text{on }\Gamma .
\end{equation}
Let $n(z)$ be the unit normal for which \eqref{eq:S} was derived.
Since $\partial_n R=R'(z)n(z)$, equation \eqref{eq:complexbc} is equivalent to
\[
\lambda R'(z)n(z)=-R(z),\qquad z\in\Gamma .
\]
Since $1/n(z)$ coincides with $i\sqrt{S'(z)}$, analytic
continuation gives
\begin{equation}\label{eq:logder}
\lambda\frac{R'(z)}{R(z)}=-i\sqrt{S'(z)} .
\end{equation}
Both sides of \eqref{eq:logder} are meromorphic near $\Gamma$ and continue along the
same paths, the left-hand side being meromorphic on all of $\C$; we continue to a
punctured neighbourhood of the origin. Near $0$ we have $\sqrt{S'(z)}=\frac{\mu}{z}(1+o(1))$, so by
\eqref{eq:degrel}
\[
\lambda\frac{R'(z)}{R(z)}=-\frac{i\mu}{z}(1+o(1))=\frac{c}{\lambda D\,z}(1+o(1))
=\frac{\lambda D}{z}(1+o(1)).
\]
Hence $R'/R$ has a simple pole at $0$ with residue $D$, that is, $R$ has a zero of order
$D$ at $0$. Since $\deg R=D$, we have
\[
R(z)=c_Dz^D,
\]
and consequently, by \eqref{eq:logder},
\[
\frac{1}{n(z)}=-\lambda\frac{R'(z)}{R(z)}=-\frac{\lambda D}{z},\qquad z\in\Gamma .
\]
Since $|n|=1$ on $\Gamma$, this gives $|z|=|\lambda|D=\sqrt c$ for every $z\in\Gamma$.
Thus $\Gamma$ is the circle of radius $\sqrt c$ centered at the origin,
and $\Om$ is a disk.

Finally, assume entire extendibility of all eigenfunctions.
The first step puts these eigenvalues in $c^{-1/2}\N$. Let $D_{r_0}$ be the disk
with $2\pi r_0=|\partial\Om|$. The Steklov asymptotics
\cite[Remark 7.2.12]{LMP23} give
\[
\sigma_k(\Om)-\sigma_k(D_{r_0})\longrightarrow0,\qquad
\sigma_{2j-1}(D_{r_0})=\sigma_{2j}(D_{r_0})=\frac{j}{r_0}.
\]
Thus $\sigma_{2j}(\Om)-\sigma_{2j-1}(\Om)\to0$. For all sufficiently large $j$,
these differences lie in the discrete set $c^{-1/2}\Z$, and hence vanish.
Such an eigenvalue admits two independent entire-extendible eigenfunctions,
so the preceding argument applies.
\end{proof}

\subsection{Essential singularities}
The next result rules out essential singularities.

\begin{proof}[{ Proof of Theorem~\ref{theorem:specific}, part~(iii)}]
Suppose, seeking a contradiction, that $u=\Re\Phi$ is a nonconstant
entire-extendible Steklov eigenfunction. Once again, by \eqref{eq:S}, we have that on
every simply connected open subset of a punctured neighbourhood of the origin, not
containing the zeros of $T'$, we have
\begin{equation}\label{eq:essid}
\Phi(z^n)-\frac{\lambda i}{\sqrt{S'(z^n)}}\Phi'(z^n)+\Phi^\sh(S(z^n))
+\lambda i\sqrt{S'(z^n)}(\Phi')^\sh(S(z^n))=0 .
\end{equation}

Choose a disk $U\subset\C$ such that
\[
|(\Phi^\sh)'(w)|\ge c>0,\qquad w\in U .
\]
On the set $V:=\{z:S(z^n)\in U\}\cap\{S'(z^n)\ne0\}$, the quantities
$\Phi^\sh(S(z^n))$, $\Phi(z^n)$ and $\Phi'(z^n)$ are bounded. Also,
$(\Phi^\sh)'(S(z^n))$ is bounded from below on $V$.

Multiplying \eqref{eq:essid} by $\sqrt{S'(z^n)}$ gives a quadratic equation
for $X=\sqrt{S'(z^n)}$. Its coefficients are bounded on $V$, and the
leading coefficient is bounded away from zero. Hence
\[
|\sqrt{S'(z^n)}|\le C,\qquad z\in V,
\]
and, as a consequence,
\[
|S'(z^n)|\le C,\qquad S(z^n)\in U .
\]
The estimate also holds at zeros of $S'(z^n)$.
Finally, recalling that $S(z^n)=T(z)$, we note that $T'(z)=nz^{n-1}S'(z^n)$, hence
\begin{equation}\label{eq:Tbound}
|T'(z)|\le C,\qquad T(z)\in U .
\end{equation}
Choose $r>0$ so that $T$ is defined on the punctured disk
$D_r^*=\{0<|z|<r\}$. Applying the area formula first on annuli
$\{\varepsilon<|z|<r\}$ and then letting $\varepsilon\downarrow0$ gives
\[
\int_{T^{-1}(U)\cap D_r^*}|T'(t)|^2\,dA(t)=\int_U N_r(w)\,dA(w),
\]
where $N_r(w)$ is the number of preimages of $w$ in $D_r^*$. The left-hand side is
finite by \eqref{eq:Tbound}, while Picard's theorem gives $N_r(w)=\infty$ for every
$w\in U$ with at most one exception. This is a contradiction.
\end{proof}

\subsection{Logarithmic singularities}
\begin{proof}[Proof of Theorem~\ref{theorem:specific}, part~(v)]First assume that $M$ is holomorphic. For each $z_0\in\Gamma$,
let $\gamma$ be a simple closed curve
satisfying $\gamma(0)=\gamma(1)=z_0$, looping counterclockwise
around $0$ once and enclosing no other zeros or poles of $S'$.

For $\varepsilon>0$ sufficiently small, let $\widetilde S$ be
the analytic continuation of $S$ along
$\gamma([\varepsilon,1-\varepsilon])$ to
$\gamma([\varepsilon,1])$, and denote by
$\sqrt{\widetilde S'}$ the corresponding analytic continuation
of $\sqrt{S'}$.

Since $S(z)=b\log z+M(z)$ and $S'$ has a simple pole at $0$,
we have
\[
\widetilde S(z)=S(z)+2\pi i b,\qquad
\sqrt{\widetilde S'(z)}=-\sqrt{S'(z)}
\]
in a neighborhood of $z_0$.

By analytic continuation of the identity in
Lemma~\ref{lem:schwarz}, we have
\[
\Phi(z)-\frac{\lambda i}{\sqrt{\widetilde S'(z)}}\Phi'(z)
+\Phi^\sh(\widetilde S(z))
+\lambda i\sqrt{\widetilde S'(z)}\,
(\Phi')^\sh(\widetilde S(z))=0,
\]
that is,
\begin{equation}\label{eq:continued_log}
\Phi(z)+\frac{\lambda i}{\sqrt{S'(z)}}\Phi'(z)
+\Phi^\sh(S(z)+2\pi i b)
-\lambda i\sqrt{S'(z)}\,(\Phi')^\sh(S(z)+2\pi i b)=0.
\end{equation}

Since $S(z)=\bar z$ on $\Gamma$, we obtain
\[
\Phi(z)+\frac{\lambda i}{\sqrt{S'(z)}}\Phi'(z)
+\overline{\Phi(z-2\pi i\bar b)}
-\lambda i\sqrt{S'(z)}\,
\overline{\Phi'(z-2\pi i\bar b)}=0.
\]
Taking complex conjugates and using that
$\overline{\sqrt{S'(z)}}=1/\sqrt{S'(z)}$ on $\Gamma$,
we obtain
\[
\overline{\Phi(z)}
-\lambda i\sqrt{S'(z)}\,\overline{\Phi'(z)}
+\Phi(z-2\pi i\bar b)
+\frac{\lambda i}{\sqrt{S'(z)}}\Phi'(z-2\pi i\bar b)=0.
\]
Hence, by the identity theorem,
\begin{equation}\label{eq:continued_log_conjugate}
\Phi(z-2\pi i\bar b)
+\frac{\lambda i}{\sqrt{S'(z)}}\Phi'(z-2\pi i\bar b)
+\Phi^\sh(S(z))
-\lambda i\sqrt{S'(z)}\,(\Phi')^\sh(S(z))=0
\end{equation}
in a neighborhood of $\Gamma$.

Consider the entire functions
\[
\Psi(z)=\Phi(z)+\Phi(z-2\pi i\bar b),\qquad
\widetilde\Psi(z)=i\big(\Phi(z)-\Phi(z-2\pi i\bar b)\big).
\]
Observe that
\[
\Psi^\sh(w)=\Phi^\sh(w)+\Phi^\sh(w+2\pi i b),
\qquad
\widetilde\Psi^\sh(w)
=-i\big(\Phi^\sh(w)-\Phi^\sh(w+2\pi i b)\big).
\]
Adding \eqref{eq:continued_log} and
\eqref{eq:continued_log_conjugate}, we obtain
\[
\Psi(z)+\frac{\lambda i}{\sqrt{S'(z)}}\Psi'(z)
+\Psi^\sh(S(z))
-\lambda i\sqrt{S'(z)}\,(\Psi')^\sh(S(z))=0.
\]
Similarly, subtracting \eqref{eq:continued_log_conjugate}
from \eqref{eq:continued_log} and multiplying by $i$,
we obtain
\[
\widetilde\Psi(z)
+\frac{\lambda i}{\sqrt{S'(z)}}\widetilde\Psi'(z)
+\widetilde\Psi^\sh(S(z))
-\lambda i\sqrt{S'(z)}\,(\widetilde\Psi')^\sh(S(z))=0.
\]

Thus both $\Psi$ and $\widetilde\Psi$ satisfy
equation~\eqref{eq:S} with $-\lambda$ in place of $\lambda$.
By Lemma~\ref{lem:schwarz} and the nonnegativity of the
Steklov spectrum, both functions must be constant.
Since
\[
2\Phi=\Psi-i\widetilde\Psi,
\]
we conclude that $\Phi$ is constant, a contradiction.

Second, assume that $M$ has a pole at $0$. We are going to show that for any $w \in \mathbb{C}$ there exist $z_j \to 0$ such that $S$ can be extended to an open set containing $z_j$ and $S(z_j)=w$. To see this, we use that the function $f(z)=z e^{M(z)/b}$ has an essential singularity at $0$ and no zeros in a punctured neighbourhood of the origin, which by Picard's theorem means that it takes any non-zero value infinitely often. Let $z_j \to 0$ be such that $f(z_j)=e^{\frac{w}{b}}$. This means that a continuation of $S$ to a simply connected open set containing $z_j$ satisfies $S(z_j)= w + 2 \pi i k_j b $, for some $k_j \in \mathbb{Z}$ depending on the continuation. To ensure that $k_j=0$, we note that if we change the simply connected open set so that it loops $-k_j$ times around the origin before reaching $z_j$, we obtain a continuation of $S$ with $S(z_j)=w$.

Finally, considering equation \eqref{eq:S} for $z=z_j$ and letting $j \to \infty$ shows that $(\Phi')^\sh(w)=0$, that is, $\Phi$ is constant.

\end{proof}

\subsection{ Schwarz functions with meromorphic derivatives}
\begin{proof}[Proof of Theorem~\ref{cor:quad}]
Let $u=\Re\Phi$ be a nonconstant entire-extendible Steklov eigenfunction. We show that all the residues of $S'$ in $\Omega$ are zero. Near
each pole $a$ of the meromorphic continuation of $S'$, integration of $S'$ gives
\[
S(z)=b\log(z-a)+M_a(z),\qquad b=\operatorname{Res}_a S',
\]
where $M_a$ is meromorphic at $a$. Theorem~\ref{theorem:specific}(v) forces $b=0$. In the simply connected domain $\Om$,
the residue theorem now gives $\int_\gamma S'(z)\,dz=0$ for every closed path $\gamma$ avoiding the poles. Thus $S'$ has
a single-valued meromorphic primitive in $\Om$, that is, $S$ is meromorphic. Note that $S$ must have a pole: otherwise Cauchy's theorem would give
\begin{equation}\label{eq:area-identity}
2i|\Om|=\int_\Gamma\bar z\,dz=\int_\Gamma S(z)\,dz=0.
\end{equation}
By Theorem~\ref{theorem:specific}(ii) all poles of $S$ are simple, and by Theorem~\ref{theorem:specific}(iv) $\Phi$ is a polynomial.

Let $D=\deg\Phi$ and $r=|\lambda|D$. At every pole $a_j$ of $S$, \eqref{eq:forlater} gives the same residue $r^2$. By Lemma~\ref{lem:Ssqrt}, $\sqrt{S'}$
 is single-valued and holomorphic away from these poles; its residue
at each pole is $-ir$ by \eqref{eq:forlater}. As $\sqrt{S'}\,dz=ds$ on $\Gamma$, the residue theorem yields, for $f$ holomorphic on a
neighbourhood of $\overline\Om$,
\[
\int_\Om f\,dA=\frac{1}{2i}\int_\Gamma fS\,dz=\pi r^2\sum_{j=1}^N f(a_j),
\qquad
\int_\Gamma f\,ds=\int_\Gamma f\sqrt{S'}\,dz=2\pi r\sum_{j=1}^N f(a_j).
\]
Taking real parts gives $\int_\Gamma h\,ds=(2/r)\int_\Om h\,dA$ for every real-valued $h$ harmonic on a neighbourhood
of $\overline\Om$. In particular, taking $h=1$ shows that the boundary and area averages agree for every such $h$. The
harmonic mean-value characterization of disks \cite[Theorem~2]{Khavinson1987}, \cite[Theorem~1.1]{PayneSchaefer1989} now gives the
conclusion.
\end{proof}

{ \begin{proof}[Proof of Corollary~\ref{cor:conjugate-pair}]
Let $F$ be a nonconstant entire function such that 
$u=\Re F$, $v=\Im F$ are Steklov eigenfunctions of $\Omega$ with eigenvalues
 $\sigma_1$ and $\sigma_2$, respectively.
Let $\gamma$ be a positively
oriented arclength parametrization of $\Gamma=\partial \Omega$. 
The Cauchy--Riemann equations together with the Steklov boundary
conditions yield
\[
\frac{d}{ds}u(\gamma(s))=-\partial_n v(\gamma(s))
=-\sigma_2 v(\gamma(s)),\qquad
\frac{d}{ds}v(\gamma(s))=\partial_n u(\gamma(s))
=\sigma_1 u(\gamma(s)).
\]
Thus, setting $f=F\circ\gamma$, we obtain
$f''+\sigma_1\sigma_2 f=0$, and hence
\[
f'(s)^2+\sigma_1\sigma_2 f(s)^2=C
\]
for some $C\in\C$. Since $f'(s)=F'(\gamma(s))\gamma'(s)$,
recalling \eqref{eq:T2} we obtain
\[
S'(z)=\frac{F'(z)^2}{C-\sigma_1\sigma_2 F(z)^2}.
\]
Therefore $S'$ extends meromorphically to $\Om$, and the result
follows from Theorem~\ref{cor:quad}.
\end{proof}}

\section{Dirichlet eigenfunctions}\label{sec:dirichlet}

Let us now return to the Dirichlet problem and Conjecture~\ref{conj:dirichlet}.
We refer to \cite{KL18} for background on holomorphic continuation of solutions of partial differential equations. For the sake of completeness, we record the following well-known result concerning complexification of global solutions  of the Helmholtz equation.

\begin{lemma}\label{lem:dir-complexification}
Let $\lambda\geq0$. Every solution of $(\Delta+\lambda)U=0$ on $\R^2$
has a unique entire holomorphic extension to $\C^2$. In the coordinates
$\zeta=x+iy$, $\eta=x-iy$, this extension, denoted by $\mathcal U$, satisfies
\begin{equation}\label{eq:dir-complexified-helmholtz}
4\partial_\zeta\partial_\eta\mathcal U+\lambda\mathcal U=0.
\end{equation}
\end{lemma}
\begin{proof}
The function $H(x,y,t)=e^{\sqrt\lambda\,t}U(x,y)$ is harmonic on
$\R^3$. Every harmonic function on $\R^n$ has an entire holomorphic
extension to $\C^n$,
see
\cite[\S5]{Aronszajn1976}.
Restricting the extension of $H$ to $t=0$ gives the required extension
of $U$.
Any two holomorphic extensions of $U$ agree on $\R^2$ and hence on $\C^2$
by the identity theorem. Likewise, $(\Delta+\lambda)\mathcal U$ is
holomorphic on $\C^2$ and vanishes on $\R^2$, so it vanishes identically.
Finally,
$\Delta=4\partial_\zeta\partial_\eta$ yields
\eqref{eq:dir-complexified-helmholtz}.
\end{proof}

\begin{figure}[ht]
\centering
\includegraphics[width=0.62\textwidth]{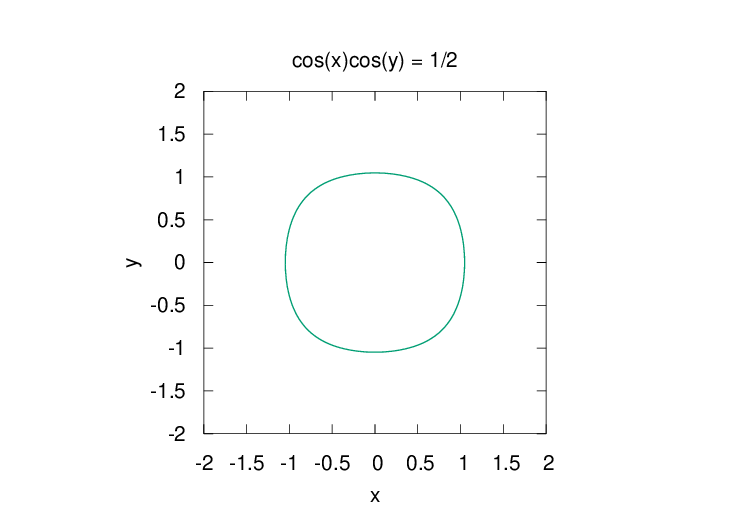}\\[2ex]
\includegraphics[width=0.62\textwidth]{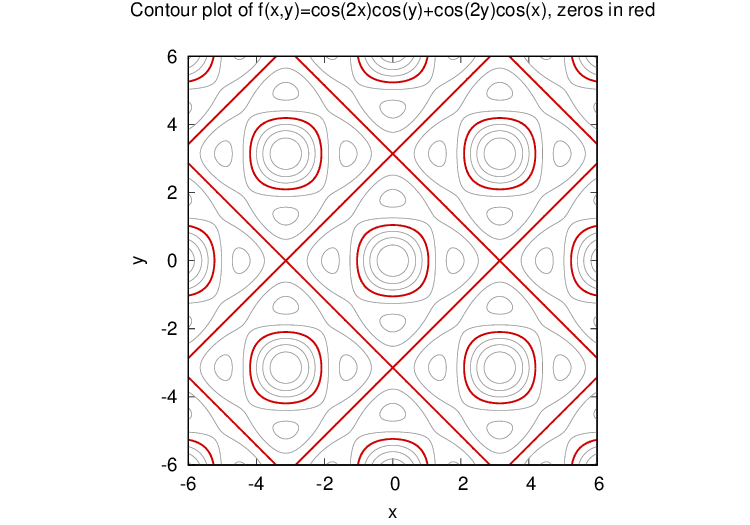}
\caption{The boundary $\cos x\cos y=\frac12$ of the domain $\Om$  (top), and the contour plot of
$f(x,y)=\cos x\cos 2y+\cos 2x\cos y$, with its nodal set in red (bottom).}
\label{fig:cos}
\end{figure}

\begin{remark}
\label{rem:existsingledir}
The existence of a single entire-extendible Dirichlet eigenfunction does not force the domain
to be an ellipse. The following example is a variation of  a classical Chladni-type figure, see \cite[Section VI.6, Figure 7]{CH}. Consider the convex analytic domain $\Om=\{(x,y)\in(-\frac\pi2,\frac\pi2)^2:\cos x\cos y>\frac12\}$, see Figure \ref{fig:cos}.
 Its first Dirichlet eigenfunction is
$f(x,y)=\cos x\cos 2y+\cos 2x\cos y$.
Indeed, $f$ satisfies $\Delta f=-5f$, and vanishes on $\{\cos x\cos y=\frac12\}$ because
\[
\cos x\cos2y+\cos2x\cos y=(2\cos x\cos y-1)(\cos y+\cos x).
\]
This factorization also shows that $f>0$ in $\Om$, so $f$ is a
first Dirichlet eigenfunction, see \cite[Corollary 4.1.33]{LMP23}.
The domain is convex because $\log\cos x+\log\cos y$ is concave on
$(-\pi/2,\pi/2)^2$, and its boundary is analytic because the gradient of
$\cos x\cos y$ does not vanish there.
\end{remark}

We now prove Theorem~\ref{thm:dir-generic}, the Dirichlet analogue
of Theorem~\ref{thm:generic}. In order to prove this result, we make use of the following lemma.

\begin{lemma}\label{lem:dir-double-point}
Let $\gamma$ be a boundary parametrization on $\Sigma_\rho$, and set
$C_\gamma(s)=(\gamma(s),\gamma^\sh(s))$. Suppose that two distinct points
$s_1,s_2$ in the interior of $\Sigma_\rho$ satisfy
\[
C_\gamma(s_1)=C_\gamma(s_2),\qquad
\gamma'(s_j)(\gamma^\sh)'(s_j)\ne0\quad(j=1,2).
\]
If
\begin{equation}\label{eq:dir-slope-obstruction}
\left|\frac{(\gamma^\sh)'(s_1)}{\gamma'(s_1)}\right|
\ne
\left|\frac{(\gamma^\sh)'(s_2)}{\gamma'(s_2)}\right|,
\end{equation}
then the domain enclosed by $\gamma(\R)$ has no nonzero
entire-extendible Dirichlet eigenfunction.
\end{lemma}

\begin{proof}
Suppose that such an eigenfunction has a global Helmholtz extension $U$,
and let $\mathcal U$ be its entire complexification from
Lemma~\ref{lem:dir-complexification}. For real $s$,
$\mathcal U(C_\gamma(s))=U(\gamma(s))=0$. The identity theorem therefore
gives $\mathcal U(C_\gamma(s))=0$ throughout the interior of the strip.

Put $p=(p_1,p_2)=C_\gamma(s_1)=C_\gamma(s_2)$, and consider the Taylor expansion of $\mathcal{U}$ centered at $p$,
$$\mathcal{U}(\xi,\eta)= \sum_{n\geq m} Q_n(\xi-p_1,\eta-p_2),$$ where $Q_n$ is homogeneous of degree $n$ and $Q_m\neq 0$. Since $\mathcal{U}$ vanishes at $p$, $m>0$; besides, \eqref{eq:dir-complexified-helmholtz} implies that
$\partial_\zeta\partial_\eta Q_m=0$, so
\[
Q_m(\zeta,\eta)=A_m\zeta^m+B_m\eta^m.\]

Finally, expanding around $s_1$ and $s_2$ gives
\begin{align*}
    0&=\mathcal{U}(C_\gamma(s))=\left(A_m \gamma'(s_1)^m + B_m (\gamma^\sh)'(s_1)^m\right)(s-s_1)^m + o(|s-s_1|^m)\\
    0&=\mathcal{U}(C_\gamma(s))=\left(A_m \gamma'(s_2)^m + B_m (\gamma^\sh)'(s_2)^m\right)(s-s_2)^m + o(|s-s_2|^m),
\end{align*}

 Since all four tangent components are nonzero and $Q_m\ne0$,
these identities imply $A_mB_m\ne0$. Consequently,
$\left(\frac{\gamma'(s_1)}{(\gamma^\sh)'(s_1)}\right)^m=\left(\frac{\gamma'(s_2)}{(\gamma^\sh)'(s_2)}\right)^m,$ which
contradicts \eqref{eq:dir-slope-obstruction}.
\end{proof}

\begin{proof}[Proof of Theorem \ref{thm:dir-generic}]
Choose $x_*\in\R$ such that
\[
a:=\gamma'(x_*+i\rho)\ne0,\qquad
b:=\gamma'(x_*-i\rho)\ne0.
\]
Such a choice is possible because the zeros of $\gamma'$ are discrete.
For sufficiently large integers $N$, put
\[
\eta_N=\rho-\frac1N,\qquad
s_1=x_*+i\eta_N,\qquad s_2=s_1+\frac\pi N,
\]
and define
\[
t_\pm(s)=\exp\bigl(\mp iN(s-x_*)-N\eta_N\bigr),
\qquad \epsilon_N=e^{-2N\eta_N}.
\]
The values of $(t_+,t_-)$ at $s_1,s_2,\bar s_1,\bar s_2$ are,
respectively,
\[
(1,\epsilon_N),\quad(-1,-\epsilon_N),\quad
(\epsilon_N,1),\quad(-\epsilon_N,-1).
\]
Consider the $2\pi$-periodic entire perturbation
\begin{equation}\label{eq:dir-perturbation}
h_N(s)=\frac1N\left[A_N\left(t_+(s)-\frac12t_+(s)^2\right)
+B_Nt_-(s)\right],\qquad \gamma_N=\gamma+h_N.
\end{equation}
Choose $A_N,B_N$ by the system
\begin{equation}\label{eq:dir-value-system}
\begin{pmatrix}1&\epsilon_N\\ \epsilon_N&1\end{pmatrix}
\begin{pmatrix}A_N\\B_N\end{pmatrix}
=\frac N2
\begin{pmatrix}
\gamma(s_2)-\gamma(s_1)\\
\gamma(\bar s_2)-\gamma(\bar s_1)
\end{pmatrix}.
\end{equation}
Since $0<\epsilon_N<1$, this system is invertible. The displayed values
of $t_\pm$ show that it gives exactly
\[
\gamma_N(s_1)=\gamma_N(s_2),\qquad
\gamma_N(\bar s_1)=\gamma_N(\bar s_2),
\]
and hence $C_{\gamma_N}(s_1)=C_{\gamma_N}(s_2)$. Furthermore, as $N\to \infty$
\[
A_N\longrightarrow\frac\pi2a,\qquad
B_N\longrightarrow\frac\pi2b.
\]
On $\Sigma_\rho$ we have $|t_\pm|\leq e$, so
\eqref{eq:dir-perturbation} yields $\|h_N\|_\rho=O(N^{-1})$.
Cauchy's estimate also gives $h_N\to0$ in $C^1(\R/2\pi\Z)$.
Thus $\gamma_N$ is a boundary parametrization of an analytic domain for all sufficiently large $N$.

Differentiating \eqref{eq:dir-perturbation} gives
\[
h_N'=-iA_Nt_+(1-t_+)+iB_Nt_-.
\]
Using $(\gamma_N^\sh)'(s)=\overline{\gamma_N'(\bar s)}$, we obtain
\begin{align*}
C_{\gamma_N}'(s_1)&\longrightarrow
\left(a,\bar b\left(1-\frac{i\pi}{2}\right)\right),\\
C_{\gamma_N}'(s_2)&\longrightarrow
\left(a(1+i\pi),\bar b\left(1+\frac{i\pi}{2}\right)\right).
\end{align*}
All four limiting coordinates are nonzero. If
$q_{j,N}=(\gamma_N^\sh)'(s_j)/\gamma_N'(s_j)$, then
\[
\frac{|q_{1,N}|}{|q_{2,N}|}\longrightarrow\sqrt{1+\pi^2}>1.
\]
Lemma~\ref{lem:dir-double-point} therefore applies to $\gamma_N$ for
large $N$, proving density.

To prove stability, regard the space of continuous $2\pi$-periodic
functions on $\Sigma_\rho$ that are holomorphic in its interior,
with the norm $\|\cdot\|_\rho$, as a real Banach space. Set
\[
F(s,t,\gamma)=C_\gamma(s)-C_\gamma(t).
\]
Since $s_1,s_2$ lie in the interior of the strip, $F$ is continuously
differentiable near $(s_1,s_2,\gamma_N)$. Its derivative with respect
to $(s,t)\in\C^2$ is the complex matrix
\[
\begin{pmatrix}
\gamma_N'(s_1)&-\gamma_N'(s_2)\\
(\gamma_N^\sh)'(s_1)&-(\gamma_N^\sh)'(s_2)
\end{pmatrix},
\]
whose determinant is
$\gamma_N'(s_1)\gamma_N'(s_2)(q_{1,N}-q_{2,N})\ne0$.
The real implicit function theorem therefore gives nearby distinct
points $s(\gamma),t(\gamma)$ with $F(s(\gamma),t(\gamma),\gamma)=0$
for every $\gamma$ sufficiently close to $\gamma_N$. The tangent
components remain nonzero and the strict inequality
\eqref{eq:dir-slope-obstruction} persists by continuity.
Lemma~\ref{lem:dir-double-point} proves the claimed stability of domains
with no nonzero entire-extendible Dirichlet eigenfunctions.

\end{proof}

Proposition~\ref{prop:densedirichlet} below gives a complementary
approximation result after possibly decreasing the strip width.
Theorem~\ref{thm:dir-generic} shows that this loss cannot in general be
{ avoided. See also \cite{EncisoPeraltaSalas2013} for related constructions of level sets of global solutions to elliptic equations.

}\begin{proposition}\label{prop:densedirichlet}
Let $\gamma$ be a boundary parametrization defined on $\Sigma_\rho$ whose real trace
parametrizes the boundary $\Gamma$ of $\Om$. There exists $0<\rho'<\rho$ such that,
for every $\varepsilon>0$, there is a boundary parametrization $\widetilde\gamma$ on
$\Sigma_{\rho'}$ with
$\|\widetilde\gamma-\gamma\|_{\rho'}<\varepsilon$ whose enclosed domain
$\widetilde\Om$ has a first Dirichlet eigenfunction with an entire Helmholtz
extension. Moreover, the first Dirichlet eigenvalues agree:
$\lambda_1(\widetilde\Om)=\lambda_1(\Om)$.
\end{proposition}

\begin{proof}
Let $u>0$ be a first Dirichlet eigenfunction of $\Om$ and write
$\lambda_1=\lambda_1(\Om)$. Analytic elliptic regularity \cite{Friedman1969} extends $u$
as a solution of $(\Delta+\lambda_1)u=0$ to a neighbourhood $N$ of
$\overline\Om$. The Hopf lemma \cite[Lemma~3.4]{GT2001} implies that
\begin{equation}\label{eq:hopf}
\max_{\Gamma}\partial_nu<0.
\end{equation}
Choose neighbourhoods $M_1,M_2$ with
$\overline\Om\subset M_1\Subset M_2\Subset N$, where
$\overline{M_2}$ is compact and has connected complement in $\R^2$.
{ The Lax--Malgrange approximation theorem \cite[Corollary~3.10.9]{Narasimhan1985}} yields, for every sufficiently small $\delta>0$, a
real-valued global solution $U_\delta$ such that
\begin{equation}\label{eq:runge}
(\Delta+\lambda_1)U_\delta=0\quad\text{in }\R^2,
\qquad \|U_\delta-u\|_{C^1(\overline{M_2})}<\delta.
\end{equation}

Apply the analytic interior estimates for the fixed Helmholtz operator
\cite{MN57} to $V_\delta=U_\delta-u$. On a fixed complex neighbourhood
$\mathcal N$ of $\{(z,\bar z):z\in\overline{M_1}\}\subset\C^2$, its holomorphic
complexification satisfies
\begin{equation}\label{eq:cplxbound}
\|\mathcal V_\delta\|_{\mathcal N}\le C\delta.
\end{equation}
Indeed, the usual factorial derivative estimates on real balls compactly contained
in $M_2$ give convergence and this bound on smaller complex balls; a finite
covering of $\overline{M_1}$ makes the neighbourhood and constant independent of
$\delta$. Use complex coordinates $(\zeta,\eta)=(x+iy,x-iy)$, and denote the
complexifications of $u$ and $U_\delta$ by $\mathcal U_0$ and
$\mathcal U_\delta$.

Set $\nu=-i\gamma'$ and $F(s,r)=\gamma(s)+r\nu(s)$. On the real axis $\nu$ is
a nonzero outward normal. For $j=0,\delta$, define
\[
G_j(s,r)=\mathcal U_j\bigl(\gamma(s)-ir\gamma'(s),
\gamma^\sh(s)+ir(\gamma^\sh)'(s)\bigr).
\]
For a fixed sufficiently small $\rho_1>0$ and $r_0>0$, these functions are
holomorphic near $\overline{\Sigma_{\rho_1}}\times\{|r|\le r_0\}$.
The identity theorem gives $G_0(s,0)=0$. By \eqref{eq:hopf}, after decreasing
$\rho_1$ and $r_0$ if necessary,
\[
|\partial_rG_0(s,0)|\ge c_0>0,
\qquad G_0(s,r)=a(s)r+O(r^2),\quad |a(s)|\ge c_0,
\]
uniformly on the closed strip. Equation \eqref{eq:cplxbound} gives
$G_\delta-G_0=O(\delta)$ there.

Choose a fixed sufficiently large $K$. For small $\delta$, on
$|r|=K\delta$ we have
\[
|G_0(s,r)|\ge\tfrac12c_0K\delta>|G_\delta(s,r)-G_0(s,r)|
\]
uniformly for $s\in\Sigma_{\rho_1}$. Rouch\'e's theorem gives exactly one
zero of $G_\delta(s,\cdot)$ in $|r|<K\delta$, counted with multiplicity;
in particular, this zero is simple.

For each $s_0\in\Sigma_{\rho_1}$, let $r_{s_0}$ be this zero. Since
$\partial_rG_\delta(s_0,r_{s_0})\ne0$, the holomorphic implicit function
theorem~\cite[\S6.1]{KP02} gives a holomorphic local solution of
$G_\delta(s,h(s))=0$ near $s_0$. Shrinking its parameter neighbourhood
if necessary, its values remain in $|r|<K\delta$. Any two such local
solutions agree on their overlap in the strip, because the zero in this
disk is unique. They therefore patch to a holomorphic function
$h_\delta$ on a neighbourhood of the closed strip. Periodicity of
$G_\delta$ and uniqueness imply that $h_\delta$ is $2\pi$-periodic.
Moreover, $G_\delta(\bar s,\bar r)=\overline{G_\delta(s,r)}$, since
$U_\delta$ is real-valued on $\R^2$. Uniqueness then gives
$h_\delta(\bar s)=\overline{h_\delta(s)}$, so $h_\delta$ is real on
the real axis. We have obtained
\begin{equation}\label{eq:hsmall}
G_\delta(s,h_\delta(s))=0,
\qquad \|h_\delta\|_{\rho_1}\le K\delta.
\end{equation}
The widths and constants above are fixed independently of $\delta$.

Fix $0<\rho'<\rho_1$. Cauchy's estimate also gives
$\|h_\delta'\|_{\rho'}=O(\delta)$. Therefore
\[
\widetilde\gamma(s)=F(s,h_\delta(s)),\qquad
\|\widetilde\gamma-\gamma\|_{\rho'}\le C_1\delta,
\]
is an admissible boundary parametrization for small $\delta$: on a thin strip it is
$C^1$-close to the original parametrization. Its real trace is a Jordan curve on
which $U_\delta$ vanishes.

It remains to see that $U_\delta$ is the first eigenfunction of the enclosed
domain $\widetilde\Om$. In a fixed real normal collar,
$\partial_r(u\circ F)$ is uniformly negative by \eqref{eq:hopf}; the same holds
for $\partial_r(U_\delta\circ F)$ by \eqref{eq:runge}. Hence $U_\delta$ is
positive on the interior side $r<h_\delta(s)$ of the perturbed boundary.
On the remaining compact interior region, positivity follows from $u>0$ and
uniform convergence. Thus $U_\delta>0$ throughout $\widetilde\Om$, so it is a
first Dirichlet eigenfunction and
$\lambda_1(\widetilde\Om)=\lambda_1(\Om)$. Taking $\delta$ small enough that
$C_1\delta<\varepsilon$ proves the assertion.
\end{proof}

\section*{Acknowledgements}
Part of this research has been conducted at the thematic program on {\it Geometric Spectral Theory and Applications} at the Isaac Newton Institute in Cambridge in 2026.

DK  is grateful to the Centre de recherches math\'ematiques in Montr\'eal for supporting his visit in spring 2018 when this project began and for providing a congenial atmosphere.
Research of IP has been partially supported by NSERC and FRQNT.
MS has been  supported by  the Spanish Ministry of Universities through the FPU contract FPU21/04230.
ST has been partially supported
by PID2023-150984NB-I00, 2021 SGR 00087, and
the CERCA Programme of the Generalitat de Catalunya.

\section*{AI usage statement}
Theorem~\ref{theorem:specific}(i), (ii), (iv) and Corollary~\ref{cor:ellipse} were proved without any AI assistance. Various AI tools were
used in developing the proofs of other statements, and for editing and verification. ChatGPT proposed
the example in Proposition~\ref{th:conjectureAfalse}, Theorem~\ref{cor:quad}, Example~\ref{prop:weighted-entire} and Theorem~\ref{theorem:specific}(v). All results were independently verified by the authors.

\end{document}